\documentclass[11pt]{article}
\usepackage{cite}
\usepackage{mathrsfs}
\usepackage{amsfonts}
\usepackage{amsmath}
\usepackage{amsfonts,amssymb,color}
\usepackage{dsfont}
\usepackage{curves}
\usepackage{mathrsfs}
\usepackage{pifont}
\usepackage{enumitem}
\usepackage{amssymb}
\usepackage{latexsym,amsmath,amssymb,amsfonts,epsfig,graphicx,cite,psfrag}
\usepackage{eepic,color,colordvi,amscd}
\usepackage{tikz}
\usetikzlibrary{shapes.geometric, arrows.meta, positioning, fit}
\usetikzlibrary{shapes, arrows.meta, positioning, calc}

\newtheorem{theorem}{Theorem}[section]

\newtheorem{lemma}{Lemma}[section]
\newtheorem{corollary}{Corollary}[section]

\newtheorem{claim}{Claim}[section]

\newcommand{\qed}{\hfill\rule{0.5em}{0.809em}}

\def\emptyset{\mbox{{\rm \O}}}

\def\qed{\hfill \ensuremath{\square}}

\def\pf{\noindent {\it Proof. }}

\usepackage[colorlinks=true,linkcolor=blue,citecolor=blue,urlcolor=blue]{hyperref}

\title{A sharp Ore-type condition for $k$-knitted graphs}
 \author{  Junran Yu$^{1}$\footnote{Email: nnuyu@foxmail.com} \; Gexin Yu$^{2}$\footnote{Corresponding author: gyu@wm.edu. }\\
	\small $^1$Institute of Mathematics, School of Mathematical Sciences\\
	\small Nanjing Normal University, 1 Wenyuan Road,  Nanjing, 210023, China\\
	\small $^2$ Department of Mathematics\\
	\small William \& Mary, Williamsburg, VA, 23185, USA
}
\date{}

\begin{document}
	\maketitle
	\begin{abstract}
		A graph $G$ of order at least $k$ is \emph{$k$-knitted} if for
		every set $S$ of $k$ vertices of $G$ and every partition
		$S_1,\ldots,S_t$ of $S$, there are vertex-disjoint connected
		subgraphs $C_1,\ldots,C_t$ of $G$ such that $S_i\subseteq V(C_i)$
		for $1\le i\le t$. We prove that for $k\ge2$ and
		$n\ge k+2\lfloor k/2\rfloor-2$, an $n$-vertex graph $G$ is
		$k$-knitted if $d_G(x)+d_G(y)\ge n+k-3$ for every pair of
		distinct nonadjacent vertices $x,y$ of $G$. The degree-sum bound
		is sharp for every such $n$, and the bound on $n$ is sharp for
		every $k\ge4$. As a corollary, we obtain the sharp minimum degree
		condition $\delta(G)\ge\lfloor(n+k)/2\rfloor-1$ in this range.
		\par\smallskip
		\noindent\textit{Keywords}\quad $k$-knitted graphs, degree sum, minimum degree, disjoint paths
	\end{abstract}

\section{Introduction}\label{sec:introduction}

All graphs considered are finite and simple unless otherwise stated.
By disjoint subgraphs we mean vertex-disjoint subgraphs.
We write $xy$ for $\{x,y\}$ and denote a path by listing its
vertices in order.
For a positive integer $r$, let $[r]=\{1,\ldots,r\}$.
A graph $G$ of order at least $2r$ is \emph{$r$-linked} if for
any $2r$ distinct vertices $x_1,\ldots,x_r,y_1,\ldots,y_r$ of $G$,
there are disjoint paths $P_1,\ldots,P_r$ in $G$ such that
$P_i$ joins $x_i$ to $y_i$ for each $i\in[r]$.

In their proof that every $22r$-connected graph is $r$-linked,
Bollob\'as and Thomason~\cite{BT96} introduced the notion of a
$(k,m)$-knit graph. Let $S_1,\ldots,S_t$ be a partition of a set
$S\subseteq V(G)$ into nonempty parts. We say that disjoint connected
subgraphs $C_1,\ldots,C_t$ of $G$ \emph{realize} this partition if
$S_i\subseteq V(C_i)$ for each $i\in[t]$.
For $1\le m\le k\le |V(G)|$, $G$ is \emph{$(k,m)$-knit} if every
partition of every $k$-set $S\subseteq V(G)$ into at least $m$
parts can be realized in $G$. A $(k,1)$-knit graph is called
\emph{$k$-knitted}. Clearly, every $2r$-knitted graph is $r$-linked.
In their study of minimal counterexamples to Hadwiger's conjecture,
Kawarabayashi and Yu~\cite{KY26} proved that every $8k$-connected
graph is $k$-knitted.

In this paper we consider degree conditions for a graph to be
$k$-knitted. For $x\in V(G)$, let $N_G(x)$ denote the neighborhood
of $x$ in $G$ and let $d_G(x)=|N_G(x)|$. As usual, $\delta(G)$
denotes the minimum degree of $G$ and $\sigma_2(G)$ the minimum
of $d_G(x)+d_G(y)$ over all pairs of distinct nonadjacent vertices
$x,y$ of $G$. If $G$ is complete, we define $\sigma_2(G)=+\infty$.

A graph of order at least $k$ is \emph{$k$-ordered Hamiltonian}
if for every sequence of $k$ distinct vertices there is a Hamiltonian
cycle that encounters them in the given order. Every such graph is
$k$-knitted. Indeed, list the vertices of each part consecutively
and take the segment of the cycle from the first to the last
vertex of each part. Faudree et al.~\cite[Theorem~1.4]{FGKLSS03}
proved that for $3\le k\le n/2$, every $n$-vertex graph $G$ with
$\sigma_2(G)\ge n+(3k-9)/2$ is $k$-ordered Hamiltonian.

Liu, Rolek and Yu~\cite[Theorem~2]{LRY19} proved that for $k\ge5$
and $n\ge2k+3$, every $n$-vertex graph $G$ with
$\delta(G)\ge(n+k)/2-1$ is $k$-knitted. They also
reported~\cite[p.~3226]{LRY19} an unpublished result of Cao,
G.~Chen, He and Hu determining the minimum degree threshold
for all $n\ge k$. 

Recall that every $2r$-knitted graph is $r$-linked.
Kawarabayashi, Kostochka and Yu~\cite[Theorem~1.1]{KKY06}
determined, for all $r\geq2$ and $n\geq2r$, the least integer
$s$ such that every graph $G$ of order $n$ with
$\sigma_2(G)\geq s$ is $r$-linked.
In particular, they showed that $s=n+2r-3$ for $n\geq4r-2$.
Clearly, every graph $G$ of order $n\geq2$ with
$\sigma_2(G)\geq n-1$ is connected.

Let $r=\lfloor k/2\rfloor$ and let $G$ be a graph of order
$n\geq k+2r-2$ with $\sigma_2(G)\geq n+k-3$.
If $k=2r$, then $G$ is $r$-linked by the above result.
If $k=2r+1$, then for any $v\in V(G)$, we have
$|V(G-v)|=n-1\geq4r-2$ and
$\sigma_2(G-v)\geq\sigma_2(G)-2\geq(n-1)+2r-3$.
Hence $G-v$ is $r$-linked.
It follows that every partition of a $k$-set
$S\subseteq V(G)$ into $r$ pairs and $k-2r$ single vertices
can be realized in $G$.
In this paper, we show that the same degree-sum condition
suffices for $G$ to be $k$-knitted.

\begin{theorem}\label{thm:main}
	Let $k\ge 2$ be an integer and let $G$ be a graph of order
	$n\ge k+2\lfloor k/2\rfloor-2$.
	If $\sigma_2(G)\ge n+k-3$, then $G$ is $k$-knitted.
\end{theorem}

For $k\ge4$ and $n\ge2k$, the bound in Theorem~\ref{thm:main}
is $\lfloor k/2\rfloor-1$ less than the integer degree-sum bound
for $k$-ordered Hamiltonicity in~\cite{FGKLSS03}.
For the sharpness of the $\sigma_2(G)$, we use the example
of Liu, Rolek and Yu~\cite{LRY19}. Let $A,B,C$ be disjoint sets with
$|A|=\lfloor(n-k+2)/2\rfloor$, $|B|=k-2$ and
$|C|=\lceil(n-k+2)/2\rceil$. Let $G_0$ be the union of the complete
graphs on $A\cup B$ and $B\cup C$. Since $E(\overline{G}_0)=\{xy:x\in A,\ y\in C\}$, we have
$\sigma_2(G_0)=n+k-4$ and
$\delta(G_0)=\left\lfloor\frac{n+k}{2}\right\rfloor-2$.
For $x\in A$ and $y\in C$, the partition
$\bigl\{\{x,y\}\bigr\}\cup\bigl\{\{v\}:v\in B\bigr\}$
of $B\cup\{x,y\}$ has no realization since $x$ and $y$ lie in different components of $G_0-B$. Thus the degree-sum condition in
Theorem~\ref{thm:main} is optimal.

For the sharpness of the bound on $n$ for $k\geq4$, we modify
a construction of Kawarabayashi, Kostochka and Yu~\cite{KKY06}.
Let $r=\lfloor k/2\rfloor$ and $n=k+m$, where $1\leq m\leq2r-3$.
Let $S,A,B$ and $\{w\}$ be pairwise disjoint sets with
$|S|=k$, $|A|=a=\lfloor(m-1)/2\rfloor$ and $|B|=b=m-1-a$.
Note that $a\leq b\leq r-2$.
Let $x_1,y_1,\ldots,x_r,y_r$ be distinct vertices of $S$.
If $k$ is odd, let $z$ be the remaining vertex of $S$.
Define a partition $\mathcal P$ of $S$ by
$$
\mathcal P=
\begin{cases}
	\{\{x_i,y_i\}:i\in[r]\}, & \text{if $k$ is even},\\[2mm]
	\{\{x_i,y_i\}:i\in[r]\}\cup\{\{z\}\}, & \text{if $k$ is odd}.
\end{cases}
$$
Let $G_1$ be the graph with vertex set $S\cup A\cup B\cup\{w\}$
such that
$$
E(\overline{G_1})=
\{x_iy_i:i\in[r]\}
\cup\{x_iu:i\in[a+1],\,u\in A\}
\cup\{y_iv:i\in[a+1],\,v\in B\}.
$$
Let $Y=\{y_1,\ldots,y_{a+1}\}$.
Since $Y$ is an independent set in $\overline{G_1}$,
$d_{\overline{G_1}}(x_i)=a+1$ and
$d_{\overline{G_1}}(y_i)=b+1$ for $i\in[a+1]$, and
$d_{\overline{G_1}}(v)\leq a+1$ for every
$v\in V(G_1)\setminus Y$, we have
$$\sigma_2(G_1)=2(n-1)-(a+b+2)=n+k-3.$$
Suppose that $\mathcal P$ can be realized in $G_1$.
Then $G_1$ contains disjoint $x_i$-$y_i$ paths $P_i$,
$i\in[r]$, with $V(P_i)\cap S=\{x_i,y_i\}$.
Since $x_iy_i\notin E(G_1)$ for each $i\in[r]$,
each $P_i$ has length at least two.
Moreover, since
$(N_{G_1}(x_i)\cap N_{G_1}(y_i))\setminus S=\{w\}$
for each $i\in[a+1]$,
at most one of $P_1,\ldots,P_{a+1}$ has length two.
Consequently, since $b\leq r-2$, we have
$$m=|V(G_1)\setminus S|
\geq\sum_{i=1}^r(|V(P_i)|-2)
\geq r+a>a+b+1=m,
$$
a contradiction. Thus the bound on $n$ in
Theorem~\ref{thm:main} is sharp for $k\geq4$.
Note that for $n=k$, the degree-sum condition forces $G$
to be complete.

Since $\sigma_2(G)\geq2\delta(G)$ and
$\lceil(n+k-3)/2\rceil=\lfloor(n+k)/2\rfloor-1$,
the following corollary follows immediately from
Theorem~\ref{thm:main}.

\begin{corollary}\label{cor:minimum-degree}
	Let $k\geq2$ be an integer and let $G$ be a graph of order
	$n\geq k+2\lfloor k/2\rfloor-2$.
	If $\delta(G)\geq\lfloor(n+k)/2\rfloor-1$,
	then $G$ is $k$-knitted.
	Moreover, the minimum degree condition is sharp.
\end{corollary}

The sharpness of the minimum degree condition follows from
the graph $G_0$ constructed above.
For $k\geq4$, the bound on $n$ is also sharp, since for
$m=2r-3$, the graph $G_1$ has order
$n=k+2r-3$ and minimum degree
$\delta(G_1)=n-r=\lfloor(n+k)/2\rfloor-1$.

Corollary~\ref{cor:minimum-degree} extends the result of
Liu, Rolek and Yu~\cite[Theorem~2]{LRY19} to $n\geq2k-2$
for even $k$ and $n\geq2k-3$ for odd $k$.
Moreover, when $n+k$ is odd, it lowers their minimum degree
bound by one.
It is worth noting that the degree-sum condition in
Theorem~\ref{thm:main} allows vertices of degree $k-1$.
Indeed, for $n\geq k+2$, the graph $G$ obtained from $K_{n-1}$
by adding a vertex of degree $k-1$ satisfies
$\delta(G)=k-1$ and $\sigma_2(G)=n+k-3$.

For $n\geq9.5(k+1)$, a stronger conclusion follows from
a result of Gould, Kostochka and Yu~\cite[Theorem~3]{GKY06}
on $H$-linked graphs (see also~\cite{FGJPPW12,KY08}).
Let $S_1,\ldots,S_t$ be a partition of a $k$-set
$S\subseteq V(G)$ and let $T_i$ be an arbitrary tree with
vertex set $S_i$ for each $i\in[t]$.
Let $R$ be the forest consisting of $T_1,\ldots,T_t$.
In the notation of~\cite{GKY06}, we have
$e(R)+c(R)=k$ and $b(R)=k-1$, since $R$ is a forest.
Thus, if
$\delta(G)\geq\lceil(n+k-1)/2\rceil-1
=\lfloor(n+k)/2\rfloor-1$,
then $G$ contains a subdivision of $R$ in which each vertex
of $S$ represents itself.
In particular, the trees $T_1,\ldots,T_t$ can be prescribed
in advance.

Under the hypotheses of Theorem~\ref{thm:main}, however,
such a subdivision need not exist.
To see this, let $G$ be obtained from $K_7$ with vertex set
$\{a,b,c,d,e,u,v\}$ by deleting the edges $ab,bc$ and $de$.
Then $\sigma_2(G)=9=n+k-3$ for $k=5$.
Let $S=\{a,b,c,d,e\}$, $S_1=\{a,b,c\}$ and $S_2=\{d,e\}$.
Let $R$ be the forest with vertex set $S$ and edge set
$\{ab,bc,de\}$.
Since $E(R)\cap E(G)=\emptyset$, any subdivision of $R$
in $G$ fixing the vertices of $S$ would require at least
three distinct internal vertices in $V(G)\setminus S$,
whereas $|V(G)\setminus S|=2$.
On the other hand, the disjoint paths $acub$ and $dve$
realize the partition $S_1,S_2$.
This observation suggests that, in proving
Theorem~\ref{thm:main}, we should choose the trees on the
parts of $S$ together with the paths replacing their edges.

In Section~\ref{sec:connector-selection}, we give a criterion
for making such a choice when each edge is replaced by a
path of length two.
In Section~\ref{sec:proof}, we prove Theorem~\ref{thm:main}.

\section{A connector-selection lemma}\label{sec:connector-selection}

Let $S_1,\ldots,S_t$ be a partition of a finite set $S$.
In the proof of Theorem~\ref{thm:main}, we shall join certain
pairs of vertices in each $S_i$ by paths of length two whose
internal vertices are distinct and lie outside $S$.
For such a path $xzy$, we call $z$ a \emph{connector} for $xy$.
We first consider the following more general problem.

For a set $X$, let $\binom{X}{2}$ denote the set of all
two-element subsets of $X$.
For a graph $F$ and $X\subseteq V(F)$, let $F[X]$ denote
the subgraph of $F$ induced by $X$.
Let $\Gamma$ be a finite set of connectors and for each
$\gamma\in\Gamma$, let
$\mathcal A_\gamma\subseteq
\bigcup_{i=1}^t\binom{S_i}{2}$.
We say that $\gamma$ is a connector for $xy$ if
$xy\in\mathcal A_\gamma$.

A pair $(F,\varphi)$ is \emph{admissible} if $F$ is a forest
with vertex set $S$ and $\varphi:E(F)\to\Gamma$ is an injection
such that $e\in\mathcal A_{\varphi(e)}$ for every $e\in E(F)$.
For each $e\in E(F)$, we call $\varphi(e)$ the connector
assigned to $e$.
A connector $\gamma$ is \emph{used} if
$\gamma\in\varphi(E(F))$ and \emph{unused} otherwise.

A \emph{refinement} $\mathcal P$ of $S_1,\ldots,S_t$ is a
partition of $S$ obtained by partitioning each $S_i$ into
$r_i$ nonempty sets, called \emph{blocks}.
We say that $\mathcal P$ \emph{splits} $S_i$ if $r_i\geq2$.
A pair $xy$ \emph{crosses} $\mathcal P$ if $x$ and $y$ belong
to distinct blocks of $\mathcal P$.
A connector $\gamma$ is \emph{active} with respect to
$\mathcal P$ if some pair in $\mathcal A_\gamma$ crosses
$\mathcal P$, and \emph{inactive} otherwise.
Let $a(\mathcal P)$ denote the number of active connectors
with respect to $\mathcal P$.

The following lemma is a consequence of Edmonds' matroid
intersection theorem~\cite{Edmonds70}.
Indeed, let $M$ be the edge-colored multigraph on $S$ obtained
by adding, for each $\gamma\in\Gamma$, an edge of color
$\gamma$ for every pair in $\mathcal A_\gamma$.
One may apply the matroid intersection theorem to the graphic
matroid of $M$ and the partition matroid in which an independent
set contains at most one edge of each color
(see also~\cite{LW20}).
We give a direct proof, as the exchange argument used below
will also be used in Section~\ref{sec:proof}.

\begin{lemma}\label{lem:connector-selection}
	There exists an admissible pair $(F,\varphi)$ such that
	$F[S_i]$ is a tree for each $i\in[t]$ if and only if
	\begin{equation}\label{eq:connector-condition}
		a(\mathcal P)\geq\sum_{i=1}^t(r_i-1)
	\end{equation}
	for every refinement $\mathcal P$ of $S_1,\ldots,S_t$.
\end{lemma}

\pf
Suppose first that $(F,\varphi)$ is an admissible pair
such that $F[S_i]$ is a tree for each $i\in[t]$.
Let $\mathcal P$ be a refinement of $S_1,\ldots,S_t$.
Since $F[S_i]$ is connected, at least $r_i-1$ edges of
$F[S_i]$ cross $\mathcal P$ for each $i\in[t]$.
As the connectors assigned to these edges are distinct
and active, \eqref{eq:connector-condition} follows.
Conversely, suppose that \eqref{eq:connector-condition}
holds for every refinement of $S_1,\ldots,S_t$.
We first describe an operation on admissible pairs.

Let $(F,\varphi)$ be an admissible pair and let $\gamma$
be an unused connector.
Suppose that $xy\in\mathcal A_\gamma$ and that $x$ and $y$
belong to the same component of $F$.
Let $e$ be an edge of the unique $x$--$y$ path in $F$.
Define $F'=F-e+xy$ and define $\varphi':E(F')\to\Gamma$ by
$$
\varphi'(f)=
\begin{cases}
	\gamma, & \text{if } f=xy,\\
	\varphi(f), & \text{otherwise}.
\end{cases}
$$
Since $x$ and $y$ belong to distinct components of $F-e$,
$(F',\varphi')$ is an admissible pair, and the components
of $F'$ have the same vertex sets as those of $F$.
We call this operation an \emph{exchange}.
Note that $\varphi(e)$ is unused in $(F',\varphi')$.
In particular, if $e=xy$, then $F'=F$ and only the connector
assigned to $e$ is changed.

Choose an admissible pair $(F,\varphi)$ with $|E(F)|$ maximum,
and let $c$ be the number of components of $F$.
Since each component of $F$ is contained in some $S_i$,
it suffices to show that $c\leq t$.

Let $\Gamma_0$ be the set of connectors that are used in
every admissible pair obtainable from $(F,\varphi)$ by a
sequence of exchanges, possibly empty.
Let
$E_0=\{e\in E(F):\varphi(e)\in\Gamma_0\}$.
Since $\Gamma_0\subseteq\varphi(E(F))$ and $\varphi$ is
injective, $|E_0|=|\Gamma_0|$.
Let $\mathcal P$ be the partition of $S$ into the vertex
sets of the components of $F-E_0$.
Clearly, $\mathcal P$ is a refinement of $S_1,\ldots,S_t$ and
$\sum_{i=1}^t r_i=c+|\Gamma_0|$.
Moreover, since $F$ is a forest, an edge of $F$ crosses
$\mathcal P$ if and only if it belongs to $E_0$.
Thus every connector in $\Gamma_0$ is active with respect
to $\mathcal P$.

We claim that every active connector belongs to $\Gamma_0$.
Suppose otherwise. By the definition of $\Gamma_0$, there
exists a sequence of exchanges resulting in an admissible
pair in which some active connector is unused.
Choose such a sequence of minimum length and let
$(F',\varphi')$ be the resulting pair.
Let $\gamma$ be an active connector unused in $(F',\varphi')$.

By the minimality of the sequence, immediately before each
exchange every active connector is used.
Hence the unused connector chosen for each exchange is
inactive, and consequently no edge inserted by an exchange
crosses $\mathcal P$.
It follows that every edge of $F'$ crossing $\mathcal P$
belongs to $E_0$ and retains its original connector.

Since $\gamma$ is active, there exists a pair
$xy\in\mathcal A_\gamma$ crossing $\mathcal P$.
By the maximality of $|E(F)|$ and the fact that
$|E(F')|=|E(F)|$, $x$ and $y$ belong to the same component
of $F'$, for otherwise we could add $xy$ to $F'$ with
connector $\gamma$.
Let $P$ be the unique $x$--$y$ path in $F'$.
Since $xy$ crosses $\mathcal P$, some edge $e$ of $P$
crosses $\mathcal P$.
Thus $e\in E_0$ and $\varphi'(e)=\varphi(e)\in\Gamma_0$.
Exchanging $e$ for $xy$ with connector $\gamma$ leaves
$\varphi(e)$ unused, contrary to the definition of $\Gamma_0$.
This proves the claim.

Therefore, by~\eqref{eq:connector-condition},
$$
|\Gamma_0|=a(\mathcal P)
\geq\sum_{i=1}^t(r_i-1)
=c+|\Gamma_0|-t.
$$
Hence $c\leq t$, as desired.
\qed

\section{Proof of Theorem~\ref{thm:main}}\label{sec:proof}

We proceed by induction on $k$.
For $k=2$, the condition $\sigma_2(G)\geq n-1$ implies that
$G$ is connected and hence $2$-knitted.
Let $k\geq3$ and suppose that the assertion holds for $k-1$.
Let $S\subseteq V(G)$ with $|S|=k$ and let $S_1,\ldots,S_t$
be a partition of $S$.
For each $x\in S$, we have
$|V(G-x)|=n-1\geq(k-1)+2\lfloor(k-1)/2\rfloor-2$
and
$\sigma_2(G-x)\geq\sigma_2(G)-2\geq(n-1)+(k-1)-3$.
Thus $G-x$ is $(k-1)$-knitted by the induction hypothesis.

If $S_i=\{x\}$ for some $i\in[t]$, then we may realize the
partition of $S\setminus\{x\}$ consisting of the remaining
parts in $G-x$ and take $C_i=G[\{x\}]$.
If $xy\in E(G[S_i])$ for some $i\in[t]$, then we may realize
the partition obtained by replacing $S_i$ with
$S_i\setminus\{x\}$ in $G-x$ and add $x$ and the edge $xy$
to the connected subgraph containing $y$.
In either case, the partition $S_1,\ldots,S_t$ can be realized
in $G$.
Hence we may assume that each $S_i$ is an independent set
of order $s_i\geq2$.

Let $H=V(G)\setminus S$ and $m=|H|=n-k$.
For $x\in V(G)$ and $Q\subseteq V(G)$, let
$N_Q(x)=N_G(x)\cap Q$ and $d_Q(x)=|N_Q(x)|$.
For each $x\in V(G)$, let
$\mu(x)=|S\setminus N_G(x)|=k-d_S(x)$.
Note that $\mu(x)\geq s_i$ for every $x\in S_i$, since
$S_i$ is independent.
For any two distinct nonadjacent vertices $x,y$ of $G$,
we have
\begin{equation}\label{eq:pair}
	d_H(x)+d_H(y)
	\geq n+k-3-d_S(x)-d_S(y)
	=m+\mu(x)+\mu(y)-3.
\end{equation}
Since $N_H(x)\cup N_H(y)\subseteq H\setminus\{x,y\}$,
it follows from~\eqref{eq:pair} that
\begin{equation}\label{eq:common}
	|N_H(x)\cap N_H(y)|
	\geq\mu(x)+\mu(y)-3+|\{x,y\}\cap H|.
\end{equation}
In particular, for any two distinct vertices $x,y\in S_i$,
we have $|N_H(x)\cap N_H(y)|\geq2s_i-3\geq1$.
Thus any two vertices in the same part can be joined by
a path of length two with its internal vertex in $H$.
However, distinct pairs of vertices may have the same
vertex as their only common neighbor in $H$.
We shall first construct disjoint trees using paths of
length two and then, if necessary, join two such trees
by a path of length three.

In the notation of Section~\ref{sec:connector-selection},
let $\Gamma=H$ and, for each $z\in H$, let
$\mathcal A_z=\bigcup_{i=1}^t\binom{N_{S_i}(z)}{2}$.
Let $(F,\varphi)$ be an admissible pair.
For each $i\in[t]$, put $F_i=F[S_i]$ and let
$J=\{i\in[t]:F_i\text{ is disconnected}\}$.
By the definition of an admissible pair, replacing each
edge $xy$ of $F$ by the path $x\varphi(xy)y$ gives a
subdivision of $F$ in $G$ with all internal vertices in $H$.

Suppose that each $F_i$ has at most two components.
Then $F$ has $t+|J|$ components and hence
$|E(F)|=k-t-|J|$.
If, for each $i\in J$, the two components of the subdivision
of $F_i$ are joined by a path of length three, with all
internal vertices of these paths distinct and in
$H\setminus\varphi(E(F))$, then the total number of
vertices of $H$ used is
$|E(F)|+2|J|=k-t+|J|$.
Let $\lambda=\max\{0,k-m\}$.
Since $k-t+|J|\leq m$ if and only if $|J|\leq t-\lambda$,
we seek an admissible pair $(F,\varphi)$ satisfying the
following conditions:
\begin{enumerate}
	\renewcommand{\labelenumi}{(\alph{enumi})}
	\item $F_i$ has at most two components for each $i\in[t]$;
	\item at least $\lambda$ of $F_1,\ldots,F_t$ are trees.
\end{enumerate}

By the hypothesis on $n$, we have $\lambda\leq3$, with
equality only if $k$ is odd.
We first show that $t\geq\lambda$.
Clearly, we may assume that $\lambda\geq2$.
For each $i\in[t]$, applying~\eqref{eq:pair} to two distinct
vertices of $S_i$, we obtain
$2m\geq m+2s_i-3$,
and hence $2s_i\leq m+3=k-\lambda+3$.
If $\lambda=2$, then $s_i\leq(k+1)/2<k$ for each $i\in[t]$,
so $t\geq2$.
If $\lambda=3$, then $k$ is odd and
$s_i\leq(k-1)/2$ for each $i\in[t]$, so $t\geq3$.
Thus $t\geq\lambda$.

Let $\mathcal P$ be a refinement of $S_1,\ldots,S_t$ and
let $r_i$ be the number of blocks of $\mathcal P$ contained
in $S_i$.
Let $I=\{i\in[t]:r_i\ge2\}$ with $p=|I|$, let
$D=\sum_{i=1}^t(r_i-1)$ and $q=a(\mathcal P)$.
We claim that there exists an admissible pair $(F,\varphi)$
satisfying \textup{(a)} and \textup{(b)} if and only if
\begin{equation}\label{eq:refinement}
	D-q\leq\min\{p,t-\lambda\}
\end{equation}
for every refinement $\mathcal P$ of $S_1,\ldots,S_t$.

Suppose first that $(F,\varphi)$ is such an admissible pair.
For each $i\in I$, deleting all edges of $F_i$ crossing
$\mathcal P$ leaves at least $r_i$ components.
Hence at least $r_i-1$ edges of $F_i$ cross $\mathcal P$
if $i\notin J$, and at least $r_i-2$ edges of $F_i$ cross
$\mathcal P$ if $i\in J$.
Since the connectors assigned to these edges are distinct
and active, we have
$$
q\geq\sum_{i\in I\setminus J}(r_i-1)
+\sum_{i\in I\cap J}(r_i-2)
=D-|I\cap J|.
$$
Consequently,
$D-q\leq|I\cap J|\leq\min\{p,t-\lambda\}$.

Conversely, suppose that~\eqref{eq:refinement} holds for
every refinement of $S_1,\ldots,S_t$.
Let $\mathcal T$ be a family of $\lambda$ pairwise disjoint
two-element sets disjoint from $V(G)$.
Adjoin the members of $\mathcal T$ to $S_1,\ldots,S_t$
as new parts and introduce $t$ new connectors
$\alpha_1,\ldots,\alpha_t$.
For each $i\in[t]$, let
$\mathcal A_{\alpha_i}=\binom{S_i}{2}\cup\mathcal T$,
and leave $\mathcal A_z$ unchanged for each $z\in H$.

Let $\mathcal P'$ be an arbitrary refinement of the enlarged
partition and let $\mathcal P$ be its restriction to $S$.
Suppose that $\mathcal P'$ splits exactly $\beta$ members
of $\mathcal T$.
Then the right-hand side of~\eqref{eq:connector-condition}
for $\mathcal P'$ is $D+\beta$.
If $\beta=0$, then $\alpha_i$ is active with respect to
$\mathcal P'$ if and only if $i\in I$.
Hence, by~\eqref{eq:refinement},
$a(\mathcal P')=q+p\geq D$.
If $\beta\geq1$, then all of $\alpha_1,\ldots,\alpha_t$
are active with respect to $\mathcal P'$.
Again by~\eqref{eq:refinement},
$a(\mathcal P')=q+t\geq D+\lambda\geq D+\beta$.
Thus~\eqref{eq:connector-condition} holds for every
refinement of the enlarged partition.

By Lemma~\ref{lem:connector-selection}, there exists an
admissible pair $(F',\varphi')$ such that each part of the
enlarged partition induces a tree in $F'$.
Let $F$ be obtained from $F'$ by deleting all vertices in
the members of $\mathcal T$ and all edges assigned a
connector in $\{\alpha_1,\ldots,\alpha_t\}$.
Let $\varphi$ be the restriction of $\varphi'$ to $E(F)$.
Clearly, $(F,\varphi)$ is an admissible pair for the original
partition.

For each $i\in[t]$, $\alpha_i$ is the only new connector
that can be assigned to an edge of $F'[S_i]$.
Hence $F_i$ is obtained from the tree $F'[S_i]$ by deleting
at most one edge, and so \textup{(a)} holds.
Moreover, each member of $\mathcal T$ induces an edge of
$F'$ whose connector belongs to
$\{\alpha_1,\ldots,\alpha_t\}$.
Since these $\lambda$ edges have distinct connectors,
at most $t-\lambda$ of $F_1,\ldots,F_t$ are disconnected.
Thus \textup{(b)} also holds, proving the claim.
We first consider the case in which
\eqref{eq:refinement} fails for some refinement
$\mathcal P$ of $S_1,\ldots,S_t$.
The following claim describes the structure of such a
refinement.

\begin{claim}\label{cl:exception}
	Suppose that some refinement $\mathcal P$ does not
	satisfy~\eqref{eq:refinement}.
	Then $k$ is odd, $n=2k-3$, $p=t-1\geq2$ and $q=1$.
	Moreover, the parts can be labeled $S_0,S_1,\ldots,S_p$
	so that $S_0$ is the only part not split by $\mathcal P$
	and $S_j=\{x_j,y_j\}$ for each $j\in[p]$.
	If $w$ is the unique active connector with respect to
	$\mathcal P$, then
	$N_H(x_j)\cap N_H(y_j)=\{w\}$
	and $N_H(x_j)\cup N_H(y_j)=H$
	for each $j\in[p]$.
\end{claim}

\pf
Let $\mathcal P$ be such a refinement and let $b=D-q$.
Since $t\geq\lambda$, we have
$b>\min\{p,t-\lambda\}\geq0$
and $q<D\leq k-t\leq m$.
In particular, $p\geq1$.
Let $L$ be the set of inactive connectors with respect to
$\mathcal P$.
Then $|L|=m-q>0$.
For each $z\in L$ and each $j\in[t]$, all neighbors of $z$
in $S_j$ belong to at most one block of $\mathcal P$.
Hence $z$ has at least $r_j-1$ nonneighbors in $S_j$ and hence
$$\mu(z)\geq\sum_{j=1}^t(r_j-1)=D.$$
Choose $i\in I$ so that $r_i$ is maximum and, subject to
this, $s_i$ is maximum.
Let $r=r_i$ and $s=s_i$. We first show that $r=s=2$.
Choose one vertex from each block of $\mathcal P$ contained
in $S_i$ and denote these vertices by $u_1,\ldots,u_r$
so that $d_L(u_1)\leq\cdots\leq d_L(u_r)$.
Since every vertex of $L$ is inactive, the sets
$N_L(u_1),\ldots,N_L(u_r)$ are pairwise disjoint.
Thus $d_L(u_1)\leq |L|/r<|L|$.
Let $z\in L\setminus N_L(u_1)$.
Since $\mu(u_1)\geq s$, $\mu(z)\geq D$ and
$|H\setminus L|=q$, it follows from~\eqref{eq:common} that
\begin{equation}\label{eq:sides}
	\frac{|L|}{r}\geq d_L(u_1)
	\geq |N_H(u_1)\cap N_H(z)|-q
	\geq s+D-2-q=b+s-2.
\end{equation}
Hence $d_L(u_j)\geq b+s-2$ for each $j\in[r]$.
On the other hand, since $u_1u_2\notin E(G)$,
by~\eqref{eq:pair} we have
$$
d_L(u_1)+d_L(u_2)
\geq m+2s-3-2q=|L|-q+2s-3.
$$
By the disjointness of $N_L(u_1),\ldots,N_L(u_r)$,
we obtain
$$
(r-2)(b+s-2)
\leq\sum_{j=3}^r d_L(u_j)
\leq |L|-d_L(u_1)-d_L(u_2)
\leq q-2s+3,
$$
where the sum is understood to be zero if $r=2$.
Substituting $q=D-b$ and simplifying, we obtain
$r(s-2)+1\leq D-(r-1)b$.
Since $s\geq r$ and $D\leq p(r-1)$, it follows that
\begin{equation}\label{eq:chain}
	(r-1)^2\leq r(s-2)+1
	\leq D-(r-1)b\leq(r-1)(p-b).
\end{equation}
In particular, $r-1\leq p-b$ and hence $b<p$.
Since $\mathcal P$ does not satisfy~\eqref{eq:refinement},
we have $b\geq t-\lambda+1$.
Consequently,
$1\leq r-1\leq p-b\leq p-t+\lambda-1\leq2$.
By~\eqref{eq:chain}, we have $r(s-2)+1\leq2(r-1)$.
Since $s\geq r\geq2$, either $r=s=2$ or $r=s=3$.

Suppose that $r=s=3$.
Then $p-b=2$, which implies that $p=t$, $\lambda=3$
and $b=p-2$.
Moreover, equality holds throughout~\eqref{eq:chain}.
Thus $D=2p$ and hence $r_j=3$ for each $j\in[t]$.
By the choice of $i$, we have $s_j=3$ for each $j\in[t]$,
and so $k=3p$.
It follows from~\eqref{eq:sides} that
$|L|\geq3(b+1)=3(p-1)=k-3=m$,
a contradiction since $|L|=m-q$ and $q=D-b=p+2>0$.

Thus $r=s=2$.
By the choice of $i$, we have $r_j=s_j=2$ for each
$j\in I$, and consequently $D=p$.
Suppose that $p=t$.
Then $k=2p$ is even and hence $\lambda\leq2$.
It follows that
$1\leq q=p-b\leq\lambda-1\leq1$.
Thus $q=1$, $\lambda=2$ and $b=p-1$.
Again, by~\eqref{eq:sides}, we have
$|L|\geq2b=2(p-1)=k-2=m$,
contrary to $|L|=m-1$.
Therefore $p\leq t-1$, and hence
$1\leq q=p-b\leq p-t+\lambda-1\leq1$.
Equality holds throughout, giving $q=1$, $p=t-1$
and $\lambda=3$.
Consequently, $k$ is odd, $n=2k-3$ and
$p=t-1\geq\lambda-1=2$.

Let $H\setminus L=\{w\}$.
Relabeling the parts if necessary, we may assume that
$S_0$ is the only part not split by $\mathcal P$ and that
$S_j=\{x_j,y_j\}$ for each $j\in[p]$.
For each $j\in[p]$, since $x_j$ and $y_j$ belong to
distinct blocks of $\mathcal P$, we have
$N_L(x_j)\cap N_L(y_j)=\emptyset$.
Thus, by~\eqref{eq:pair},
$$|L|+2=m+1
	\leq d_H(x_j)+d_H(y_j)
	\leq |N_L(x_j)\cup N_L(y_j)|+2
	\leq |L|+2.$$
Equality throughout implies that both $x_j$ and $y_j$
are adjacent to $w$ and that
$N_L(x_j)\cup N_L(y_j)=L$.
This proves the claim.
\qed

\begin{claim}\label{cl:direct}
	In the setting of Claim~\ref{cl:exception}, the partition
	$S_0,S_1,\ldots,S_p$ can be realized in $G$.
\end{claim}

\pf
Let $C_p$ be the path $x_pwy_p$ and let $L=H\setminus\{w\}$.
We first construct a connected subgraph $C_0$ of
$G[S_0\cup L]$ containing $S_0$ and then find disjoint
$x_j$-$y_j$ paths of length three for each $j\in[p-1]$ with all
internal vertices in $L\setminus V(C_0)$.

Let $s=|S_0|=k-2p$.
Then $s$ is odd and $s\geq3$.
For each $j\in[p]$, let $A_j=N_L(x_j)$ and $B_j=N_L(y_j)$.
By Claim~\ref{cl:exception}, we have
$L=A_j\sqcup B_j$ with $j\in[p]$ and
$|L|=k-4=2p+s-4$.
By relabeling $S_1,\ldots,S_{p-1}$ and interchanging
$x_j$ and $y_j$ if necessary, we assume that
$a=|A_1|=\min\{|A_j|,|B_j|:j\in[p-1]\}$.
Since $|L|$ is odd, $|B_1|\geq a+1$.

Let $d=\min_{v\in L}\mu(v)$.
Since each vertex of $L$ is adjacent to exactly one of
$x_j$ and $y_j$ for each $j\in[p]$, we have $d\geq p$.
For each $v\in B_1$, we have $x_1v\notin E(G)$ and
$N_H(x_1)=A_1\cup\{w\}$.
Since $\mu(x_1)\geq2$, it follows from~\eqref{eq:common} that
\begin{equation}\label{eq:minside}
	p\leq d\leq\mu(v)
	\leq |N_H(x_1)\cap N_H(v)|
	\leq a+1
	\quad(v\in B_1).
\end{equation}
In particular, $a\geq p-1$.
Choose $z\in L$ with $\mu(z)=d$.
If $a=p-1$, we choose $z\in B_1$, since in this case
\eqref{eq:minside} gives $\mu(v)=d=p$ for every $v\in B_1$.

Since $z$ has exactly one nonneighbor in each $S_j$,
$j\in[p]$, we have $|S_0\setminus N_G(z)|=d-p$.
For each $x\in S_0\setminus N_G(z)$, we have $\mu(x)\geq s$.
As $H\setminus B_1=A_1\cup\{w\}$, by~\eqref{eq:common},
$$
\begin{aligned}
	|N_{B_1}(x)\cap N_{B_1}(z)|
	\geq |N_H(x)\cap N_H(z)|-(a+1)
	\geq s+d-a-3
	=|B_1|-p+1+(d-p)
	\geq d-p+1>0.
\end{aligned}
$$
For each such $x$, choose
$z_x\in N_{B_1}(x)\cap N_{B_1}(z)$.
The vertices $z_x$ need not be distinct.
Let $U=\{z\}\cup\{z_x:x\in S_0\setminus N_G(z)\}$
and $C_0=G[S_0\cup U]$.
Clearly, $C_0$ is connected and
$z\in U\subseteq B_1\cup\{z\}$ with $|U|\leq d-p+1\leq a-p+2$.

Let $T=\bigcup_{j=1}^{p-1}S_j$ and $L'=L\setminus U$.
Let $K$ be the bipartite graph with partite sets $T$ and
$L'$ whose edges are all the edges of $G$ joining $T$ to $L'$.
By the choice of $A_1$, we have
$d_K(x)\geq a-|U|\geq p-2$ with $x\in T$
and $d_K(y_1)\geq a+1-|U|\geq p-1$.
We also have $d_K(x_1)\geq p-1$.
Indeed, if $a=p-1$, then $d=p$ and $U=\{z\}\subseteq B_1$
by the choice of $z$, so $d_K(x_1)=a=p-1$.
If $a\geq p$, then $U\cap A_1\subseteq\{z\}$ and hence
$d_K(x_1)\geq a-1\geq p-1$.
Since $L'=N_K(x_1)\sqcup N_K(y_1)$, it follows that
$|L'|=d_K(x_1)+d_K(y_1)\geq2p-2=|T|$.
We claim that $K$ has a matching saturating $T$.
Let $\emptyset\neq X\subseteq T$ and let
$N_K(X)=\bigcup_{x\in X}N_K(x)$.
If $S_j\subseteq X$ for some $j\in[p-1]$, then
$N_K(X)=L'$ and hence $|N_K(X)|\geq|T|\geq|X|$.
Otherwise, $|X\cap S_j|\leq1$ for each $j\in[p-1]$,
and so $|X|\leq p-1$.
If $|X|\leq p-2$, then $|N_K(X)|\geq p-2\geq|X|$.
If $|X|=p-1$, then $|X\cap S_1|=1$ and hence
$|N_K(X)|\geq\min\{d_K(x_1),d_K(y_1)\}
\geq p-1=|X|$.
Thus the claim follows from Hall's theorem.
For a matching $M$ of $K$ saturating $T$, let $\psi(x)$
denote the vertex matched to $x\in T$ under $M$.
Choose such a matching $M$ so that
$\psi(x_j)\psi(y_j)\in E(G)$ for as many $j\in[p-1]$
as possible.
Suppose that $v=\psi(x_j)$ and $v'=\psi(y_j)$ are
nonadjacent for some $j\in[p-1]$.
Let $R=L'\setminus\psi(T)$.
Since $v,v'\in L$, we have $\mu(v),\mu(v')\geq d$.
By~\eqref{eq:common},
$|N_H(v)\cap N_H(v')|\geq2d-1$.
Since $H=\{w\}\sqcup U\sqcup\psi(T)\sqcup R$ and at most
$|\psi(T)|-2=2p-4$ common neighbors of $v$ and $v'$ belong
to $\psi(T)$, we have
$|N_R(v)\cap N_R(v')|
\geq2d-1-(|U|+1)-(2p-4)\geq d-p+1>0$.
Let $u\in N_R(v)\cap N_R(v')$.
If $u\in A_j$, replace $x_jv$ by $x_ju$ in $M$.
If $u\in B_j$, replace $y_jv'$ by $y_ju$ in $M$.
In either case, the resulting matching still saturates $T$
and increases by one the number of pairs whose matched
vertices are adjacent in $G$, contrary to the choice of $M$.

For each $j\in[p-1]$, let $C_j$ be the path
$x_j\psi(x_j)\psi(y_j)y_j$.
Then $C_0,C_1,\ldots,C_p$ are pairwise disjoint connected
subgraphs of $G$ realizing the partition $S_0,S_1,\ldots,S_p$.
\qed

In view of Claims~\ref{cl:exception} and~\ref{cl:direct},
we assume that~\eqref{eq:refinement} holds for every
refinement of $S_1,\ldots,S_t$.
We return to the original indexing of the parts.
By the argument above, there exists an admissible pair
$(F,\varphi)$ satisfying \textup{(a)} and \textup{(b)}.
For any such pair $(F,\varphi)$, let $W=\varphi(E(F))$.
Recall that $F_i=F[S_i]$ and
$J=\{i\in[t]:F_i\text{ is disconnected}\}$.
For each $i\in J$, let $X_i$ and $Y_i$ be the vertex sets
of the two components of $F_i$, and let
$\mathcal D=\bigcup_{i\in J}\{X_i,Y_i\}$.
Since $|W|=|E(F)|=k-t-|J|$ and $|J|\leq t-\lambda$, we have
$|H\setminus W|
=m-k+t+|J|
\geq t-\lambda+|J|
\geq2|J|=|\mathcal D|$.
Thus there exists an injection from $\mathcal D$ to
$H\setminus W$.
We call such an injection an \emph{assignment} and denote
by $z_P$ the vertex assigned to $P\in\mathcal D$.
Our aim is to find an admissible pair $(F,\varphi)$
satisfying \textup{(a)} and \textup{(b)} and an assignment
$P\mapsto z_P$ such that, for each $i\in J$, there exist
$x_i\in X_i$ and $y_i\in Y_i$ for which
$x_i z_{X_i}z_{Y_i}y_i$ is a path in $G$.
Following the approach of~\cite{FGKLSS03,KKY06,KY08},
we choose among all admissible pairs $(F,\varphi)$
satisfying \textup{(a)} and \textup{(b)} and all their
assignments, a pair $(F,\varphi)$ and an assignment
$P\mapsto z_P$ such that
\begin{enumerate}
	\renewcommand{\labelenumi}{(\roman{enumi})}
	\setlength{\itemsep}{0pt}
	\setlength{\topsep}{3pt}
	\setlength{\parskip}{0pt}
	\item $|J|$ is minimum,
	\item subject to \textup{(i)},
	$|\{P\in\mathcal D:d_P(z_P)>0\}|$ is maximum,
	\item subject to \textup{(i)} and \textup{(ii)},
	$|\{i\in J:z_{X_i}z_{Y_i}\in E(G)\}|$ is maximum.
\end{enumerate}
Let $A=\{z_P:P\in\mathcal D\}$.
Then $|A|=2|J|$ and $A\cap W=\emptyset$.
By \textup{(i)}, we have
\begin{equation}\label{eq:separate}
	d_{X_i}(z)d_{Y_i}(z)=0
	\quad(i\in J,\ z\in H\setminus W).
\end{equation}
Indeed, suppose that some $z\in H\setminus W$ has neighbors
$x\in X_i$ and $y\in Y_i$ for some $i\in J$.
Then $xy\in\mathcal A_z$.
Since $x$ and $y$ belong to distinct components of $F$,
adding $xy$ to $F$ and assigning $z$ to $xy$ yields an
admissible pair satisfying \textup{(a)} and \textup{(b)}
with one fewer disconnected part.
By the above counting argument, the resulting admissible
pair also admits an assignment, contrary to \textup{(i)}.
For each $z\in H\setminus W$, let $c(z)$ denote the number
of components of $F$ containing no neighbor of $z$.
By~\eqref{eq:separate}, for each $i\in J$, at least one
of the two components of $F_i$ contains no neighbor of $z$.
Consequently, $c(z)\geq |J|$ for each $z\in H\setminus W$.

Let $P\in\mathcal D$ and $w\in H\setminus A$.
We say that $w$ can \emph{replace} $z_P$ if, after at most
one exchange in $(F,\varphi)$, we can assign $w$ to $P$
in place of $z_P$ while leaving the vertices assigned to
all other members of $\mathcal D$ unchanged.
Recall that an exchange preserves the vertex sets of the
components of $F$ and hence leaves $\mathcal D$ unchanged.

The following lemma is an analogue of the Vertex Exchange
Lemma of Liu, Rolek and Yu~\cite[Lemma~2]{LRY19}.

\begin{lemma}\label{lem:vertex-exchange}
	Let $P\in\mathcal D$ and $z=z_P$.
	At most $\mu(z)-c(z)$ vertices of $H\setminus A$
	cannot replace $z$.
\end{lemma}

\pf
Clearly, every vertex of $H\setminus(A\cup W)$ can replace
$z$ without an exchange.
Thus it suffices to consider the vertices of $W$.
For each component $T$ of $F$, choose a root of $T$ in
$V(T)\cap N_G(z)$ if possible, and otherwise choose an
arbitrary vertex of $T$ as its root.
Let $R$ be the set of roots of the components of $F$.
By the choice of the roots, we have
$|R\setminus N_G(z)|=c(z)$.
For each $b\in S\setminus R$, let $e_b$ be the first edge
on the unique path in $F$ from $b$ to the root of its
component.
Clearly, the mapping $b\mapsto\varphi(e_b)$ is a bijection
from $S\setminus R$ to $W$.

We claim that $\varphi(e_b)$ can replace $z$ for every
$b\in N_S(z)\setminus R$.
Let $b\in N_S(z)\setminus R$, let $a$ be the root of the
component of $F$ containing $b$, and let $w=\varphi(e_b)$.
By the choice of $a$, we have $az\in E(G)$.
Since $a$ and $b$ belong to the same part and
$z\in N_H(a)\cap N_H(b)$, we have $ab\in\mathcal A_z$.
As $z\notin W$ and $e_b$ lies on the unique $a$-$b$ path
in $F$, we may exchange $e_b$ for $ab$ with connector $z$.
Note that if $ab\in E(F)$, then $e_b=ab$ and only the
connector assigned to $ab$ is changed.
After this exchange, the set of used connectors is
$(W\setminus\{w\})\cup\{z\}$, which is disjoint from
$(A\setminus\{z\})\cup\{w\}$.
Hence $w$ can replace $z$, proving the claim.

It follows that every vertex of $H\setminus A$ that cannot
replace $z$ corresponds to a distinct vertex of
$S\setminus(R\cup N_G(z))$.
Since
$|S\setminus(R\cup N_G(z))|
=|S\setminus N_G(z)|-|R\setminus N_G(z)|
=\mu(z)-c(z)$,
the lemma follows.
\qed

\begin{claim}\label{cl:neighbor}
	For each $P\in\mathcal D$, $z_P$ has a neighbor in $P$.
\end{claim}

\pf
Suppose to the contrary that $z=z_X$ has no neighbor in $X$
for some $X\in\mathcal D$.
Let $x\in X$.
For each $P\in\mathcal D$ with $xz_P\in E(G)$, we have
$P\neq X$ and $d_P(z)=0$.
Indeed, if $d_P(z)>0$, then interchanging the vertices
assigned to $X$ and $P$ would increase the number of
members of $\mathcal D$ containing a neighbor of their
assigned vertex, contrary to \textup{(ii)}.
Since $z$ has no neighbor in $X$, it follows that
$c(z)\geq d_A(x)+1$.
Moreover, no vertex of $N_H(x)\setminus A$ can replace $z$,
for otherwise we would again contradict \textup{(ii)}.
Thus, by Lemma~\ref{lem:vertex-exchange},
$d_H(x)-d_A(x)\leq\mu(z)-c(z)
\leq\mu(z)-d_A(x)-1$.
On the other hand, since $xz\notin E(G)$ and $\mu(x)\geq2$,
it follows from~\eqref{eq:common} that
$\mu(z)\leq |N_H(x)\cap N_H(z)|\leq d_H(x)\leq\mu(z)-1$,
a contradiction.
\qed

By Claim~\ref{cl:neighbor}, we choose
$x_i\in X_i$ and $y_i\in Y_i$ for each $i\in J$ such that
$x_i z_{X_i},y_i z_{Y_i}\in E(G)$.

\begin{claim}\label{cl:middle}
	For each $i\in J$, $z_{X_i}z_{Y_i}\in E(G)$.
\end{claim}

\pf
Suppose to the contrary that $u=z_{X_i}$ and $v=z_{Y_i}$
are nonadjacent for some $i\in J$.
Let $x=x_i$, $y=y_i$ and let
$M=N_H(x)\cap N_H(v)$ and $M'=N_H(y)\cap N_H(u)$.
Since $xu,yv\in E(G)$, it follows from~\eqref{eq:separate}
that $xv,yu\notin E(G)$.
Since $\mu(x),\mu(y)\geq2$, by~\eqref{eq:common} we have
$|M|\geq\mu(v)$ and $|M'|\geq\mu(u)$.

We claim that no vertex of $M\setminus A$ can replace $u$.
Indeed, if some $w\in M\setminus A$ could replace $u$,
then $xwvy$ would be a path in $G$.
Since an exchange preserves the vertex sets of the components
of $F$ and $xw\in E(G)$, such a replacement would preserve
\textup{(i)} and \textup{(ii)}.
Moreover, as $wv\in E(G)$ and all other assigned vertices
remain unchanged, this would contradict \textup{(iii)}.
Similarly, no vertex of $M'\setminus A$ can replace $v$.
Applying Lemma~\ref{lem:vertex-exchange} to $X_i$ and $Y_i$
respectively, we obtain
$|M\setminus A|\leq\mu(u)-c(u)$
and $|M'\setminus A|\leq\mu(v)-c(v)$.

By~\eqref{eq:separate}, no vertex of $A$ is adjacent to
both $x$ and $y$.
Thus $M\cap A$ and $M'\cap A$ are disjoint.
Moreover, since $uv\notin E(G)$, neither of these two sets
contains $u$ or $v$.
Consequently,
$$
|A|-2\geq |M\cap A|+|M'\cap A|
	\geq |M|+|M'|-\mu(u)-\mu(v)+c(u)+c(v)
	\geq c(u)+c(v)
	\geq 2|J|=|A|,
$$
a contradiction. The second inequality holds by $|M\cap A|+|M'\cap A|
=|M|+|M'|-|M\setminus A|-|M'\setminus A|$
\qed

We are now ready to complete the proof of
Theorem~\ref{thm:main}.
For each $i\in[t]$, let $F_i'$ be the subgraph of $G$
obtained from $F_i$ by replacing each edge $ab$ of $F_i$
by the path $a\varphi(ab)b$.
For $i\notin J$, let $C_i=F_i'$.
For $i\in J$, by Claims~\ref{cl:neighbor} and~\ref{cl:middle},
$x_i z_{X_i}z_{Y_i}y_i$ is a path in $G$ joining the two
components of $F_i'$.
Let
$C_i=F_i'\cup x_i z_{X_i}z_{Y_i}y_i$.
Since $\varphi$ and $P\mapsto z_P$ are injections with
disjoint images in $H$, the graphs $C_1,\ldots,C_t$ are
pairwise disjoint trees with $S_i\subseteq V(C_i)$ for
each $i\in[t]$.
Thus the partition $S_1,\ldots,S_t$ can be realized in $G$.
Since $S$ and its partition were chosen arbitrarily,
$G$ is $k$-knitted.
This completes the proof of Theorem~\ref{thm:main}.
\qed

{\section*{Declaration of generative AI use.}
ChatGPT was used to assist in discussing proof strategies, checking proofs, and polishing the
exposition of this paper. The authors have carefully reviewed all outputs and take full responsibility for all result of the manuscript.	
}

\end{document}